\documentclass[11pt,letterpaper]{article}
\usepackage[T1]{fontenc}
\usepackage{lmodern,amsmath,amssymb,amsthm}
\usepackage[margin=1.07in]{geometry}
\usepackage[hidelinks]{hyperref}
\newtheorem{theorem}{Theorem}
\newtheorem{lemma}[theorem]{Lemma}
\newtheorem{corollary}[theorem]{Corollary}
\newtheorem{proposition}[theorem]{Proposition}
\newcommand{\Aut}{\operatorname{Aut}}
\newcommand{\Ad}{\operatorname{Ad}}
\newcommand{\Lie}{\operatorname{Lie}}
\newcommand{\End}{\operatorname{End}}
\newcommand{\im}{\operatorname{im}}
\newcommand{\g}{\mathfrak g}
\newcommand{\m}{\mathfrak m}
\newcommand{\h}{\mathfrak h}

\newcommand{\A}{\mathcal{A}}

\newcommand{\Z}{\mathbb Z}
\newcommand{\R}{\mathbb R}
\newcommand{\C}{\mathbb C}
\newcommand{\U}{\mathrm U}
\newcommand{\PP}{\mathbb P}

\newcommand{\D}{\mathcal D}
\newcommand{\tr}{\operatorname{tr}}

\newtheorem{result}{Theorem}

\newtheorem{stepmark}{Lemma}[section]
\theoremstyle{definition}
\newtheorem{example}[stepmark]{Example}
\theoremstyle{remark}
\newtheorem*{extensionremark}{Remark}
\AtBeginDocument{%
  \setlength{\abovedisplayskip}{8pt plus 2pt minus 3pt}%
  \setlength{\belowdisplayskip}{8pt plus 2pt minus 3pt}%
}
\hypersetup{pdfauthor={Nir Avni and Tsachik Gelander},
pdftitle={Nielsen orbits and invariant measures in compact Lie groups},
colorlinks=true,linkcolor=black,citecolor=black,urlcolor=black}

\title{\vspace{-1.5em}Nielsen orbits and invariant measures\\in compact Lie groups}
\author{Nir Avni \and Tsachik Gelander}\date{}
\begin{document}
\maketitle\vspace{-1.8em}
\begin{abstract}
Let \(n\ge3\) and let \(G\) be a compact Lie group. We prove the
measure classification conjecture for the action of \(\Aut(F_n)\)
on \(\operatorname{Hom}(F_n,G)\). In analogy with Ratner's theorem,
every ergodic invariant probability is algebraic. It is the normalized
restriction of product Haar measure on \(H^n\), for some closed subgroup
\(H\le G\), to the components indexed by a single \(\Aut(F_n)\)-orbit of
generating tuples in \(H/H^\circ\). These unions of components are
precisely the orbit closures. When \(G\) is connected,
the action on the dense representations is uniquely ergodic.
For connected semisimple \(G\), every dense representation maps two
members of some free basis to a dense generating pair. More generally,
for connected \(G\), the condition \(\dim(G/[G,G])<n\) is necessary
and sufficient for \emph{every} dense representation to be redundant.

Another main result is a fixed point theorem for free groups.
\emph{If \(F_n\) acts by isometries on a finite-dimensional Euclidean
space and each proper free factor fixes a point, then \(F_n\) has a
global fixed point.} We prove this theorem by averaging Hodge volumes.
Combined with a recent theorem of Hanany \cite{H}, it implies a compact
form of Zelmanov's conjecture. Every finite-dimensional unitary
representation of \(F_n\) with finite image on each proper free factor
has finite image. For the monodromy step we rely on rigidity of harmonic
maps to symmetric spaces and Bruhat--Tits buildings, following
Lasell--Ramachandran~\cite{LR}, Corlette~\cite{Corlette} and
Gromov--Schoen~\cite{GS}. A second application of the fixed
point theorem allows us to compare the Lie algebras of the closed
subgroups generated by different subtuples.
\end{abstract}

\section*{Introduction}

Fix \(n\ge3\) and put \(\A=\Aut(F_n)\). We identify
\(\operatorname{Hom}(F_n,G)\) with \(G^n\) by choosing a free basis.
The group \(\A\) acts by changes of basis. We write
\(\operatorname{Epi}(F_n,G)\) for the space of representations with
dense image. We call such a representation redundant if its restriction
to some proper free factor is dense. All closures in compact groups
are ordinary closures.

For a compact connected Lie group \(G\), the second author proved in 2008
that product Haar measure on \(G^n\) is ergodic under \(\A\)
\cite{G08}. In particular, its projection to \(G^n/G\) is ergodic
under \(\operatorname{Out}(F_n)\), as conjectured by Goldman.
This ergodicity theorem led the first author to conjecture
the following strengthening \cite[Conjecture 2.7]{G}.

\begin{theorem}[Unique ergodicity]\label{unique}
Let \(n\ge3\) and let \(G\) be a compact connected Lie group. Product Haar measure
\(m_G^{\otimes n}\) is the unique \(\Aut(F_n)\)-invariant Borel
probability measure on \(\operatorname{Epi}(F_n,G)\).
\end{theorem}

Our general result is an analogue of Ratner's measure classification
theorem for unipotent flows \cite{Ratner}. In both settings every
ergodic invariant probability is \emph{algebraic}. In Ratner's theorem
the measure is the invariant probability on a closed orbit of a
subgroup. In our setting it is induced by Haar measure on a closed
subgroup of \(G\), as follows.

For a closed subgroup \(H\le G\) write
\[
       \pi_H:H^n\longrightarrow (H/H^\circ)^n .
\]
Given a Nielsen orbit \(\mathcal O\) of generating tuples in the finite
group \(H/H^\circ\), put
\[
      Y(H,\mathcal O)=\pi_H^{-1}(\mathcal O),\qquad
      \nu_{H,\mathcal O}=
      \frac{m_H^{\otimes n}|_{Y(H,\mathcal O)}}
           {m_H^{\otimes n}(Y(H,\mathcal O))},
\]
where \(m_H\) denotes Haar probability. We call a probability measure
on \(G^n\) \emph{algebraic} if it is of the form \(\nu_{H,\mathcal O}\).
Equivalently, choose a component tuple uniformly in \(\mathcal O\)
and then choose the entries independently according to translated
Haar measure on \(H^\circ\) in the indicated components.
For connected \(H\) this simply gives product Haar on \(H^n\).

\begin{theorem}[Measure classification and orbit closures]\label{main}
Let \(n\ge3\) and let \(G\) be a compact Lie group, possibly disconnected.
\begin{enumerate}
\item The ergodic \(\Aut(F_n)\)-invariant Borel probabilities on
\(G^n\) are precisely the algebraic measures. Each
\(\nu_{H,\mathcal O}\) gives full mass to representations dense in
\(H\), and the parameters \(H,\mathcal O\) are unique.
\item For every \(\rho:F_n\to G\), put
\(H=\overline{\rho(F_n)}\) and \(\mathcal O=\A\pi_H(\rho)\). Then
\[
                   \overline{\A\rho}=Y(H,\mathcal O).
\]
\end{enumerate}
\end{theorem}

This proves the measure classification conjecture
\cite[Conjecture 2.6]{G}. By ergodic decomposition, every invariant
probability is a mixture of algebraic measures. On the space of dense
representations only \(H=G\) occurs. Thus there is exactly one ergodic
probability for each Nielsen orbit of generating tuples in
\(G/G^\circ\). When \(G\) is connected there is just one such orbit,
which proves Theorem~\ref{unique}. In this case the orbit of every
dense representation is dense in \(G^n\) by Theorem~\ref{main}(2).

Cantat, Dupont and Martin-Baillon \cite{CDM}
proved a stabilization theorem for sufficiently large free rank in terms
of the target. In their range the generating tuples of each component group also
form a single orbit. Theorem~\ref{main} allows every free rank from
three onwards.

Alex Lubotzky coined the name \emph{baby Wiegold conjecture}
\cite[Conjecture 8.1]{G}. The following proves its compact analogue
\cite[Conjecture 2.8]{G} on the dense locus.

\begin{corollary}[Compact baby Wiegold conjecture]\label{characters}
Let \(n\ge3\). For every infinite compact Lie group \(G\), the
\(\operatorname{Out}(F_n)\)-action on \(\operatorname{Epi}(F_n,G)/G\)
has no finite orbits and every invariant probability is nonatomic.
More generally, for any compact Lie group \(G\), a conjugacy class in
\(\operatorname{Hom}(F_n,G)/G\) has finite orbit if and only if the
representation has finite image.
\end{corollary}

\paragraph{Redundancy.}
Another main result answers \cite[Question 2.9]{G}. In a compact
connected semisimple Lie group, \emph{every} dense generating \(n\)-tuple
can be transformed by Nielsen moves into one whose first two entries
already generate a dense subgroup. This holds regardless of the number
of simple factors. In general the only further obstruction comes from
the torus quotient.

\begin{theorem}[Redundancy]\label{redundancy}
Let \(n\ge3\), let \(G\) be a compact connected Lie group and put
\(r=\dim(G/[G,G])\).
Then \(r<n\) if and only if \emph{every} dense representation
\(F_n\to G\) is redundant.
More precisely, every dense representation restricts densely to
a free factor of rank at most
\[
                        \min\{n,\max\{2,r\}\}.
\]
For nonabelian \(G\) this bound is sharp. For a nontrivial torus the
sharp bound is \(\min\{n,r\}\).
\end{theorem}

Compactness is essential. Minsky \cite{Minsky} exhibited dense
primitive-stable representations into \(\operatorname{PSL}_2(\C)\)
which are Schottky on every nontrivial proper free factor. By freeness
they lift to \(\operatorname{SL}_2(\C)\). Each lift is dense, since its
image closure has index at most two in a connected group. These lifts
are \emph{nonredundant}. In fact every proper free factor has discrete image.

For an individual dense representation, the last section determines
the least possible rank of a free factor with dense image. For earlier
work on redundancy and irredundant generating sets see \cite{G,GM,CV}.

\paragraph{Two main ingredients that are of independent interest.}
Suppose that \(g_1,g_2,g_3\) generate a dense subgroup of a compact
connected simple Lie group \(G\). We would like to use Nielsen moves
to obtain a triple whose first two entries already generate a dense
subgroup of \(G\). Even arranging that these two elements generate
an \emph{infinite} subgroup presents a serious difficulty.
We resolve this by averaging Hodge volumes over a space of unitary
characters. The passage from infinite to dense generation involves
a second idea, an infinitesimal comparison of the closed subgroups
generated by different pairs.

\begin{result}[A compact Zelmanov conjecture]\label{finiteimages}
Let \(n\ge3\). If \(\rho:F_n\to\U(d)\) has finite image on every
proper free factor, then \(\rho(F_n)\) is finite.
More precisely, for fixed positive integers \(n,d,b\) with \(n\ge3\), there are only finitely many
unitary conjugacy classes satisfying
\begin{equation}\label{law}
 \rho(w)^b=1 \qquad\text{whenever }w\text{ belongs to a proper free factor}.
\end{equation}
All have finite image.
\end{result}

The name refers to Zelmanov's conjecture \cite{Z} in the formulation
of \cite[\S4]{G}. It predicts virtual solvability of a complex linear
image if all primitive elements have the same characteristic
polynomial. Theorem~\ref{finiteimages} imposes a torsion condition
on every element of every proper free factor and concludes finiteness.
From the orbit closure theorem we also obtain
Zelmanov's conjecture itself for unitary representations. In fact,
finitely many characteristic polynomials on the primitive elements
suffice for virtual abelianness (Corollary~\ref{primitive}).

\paragraph{A fixed point theorem for free groups.}
Suppose that any \(n-1\) of \(n\) isometries of \(\R^d\)
have a common fixed point. If
\(n\ge d+2\), Helly's theorem applied to their affine fixed point
sets gives a point fixed by all \(n\) isometries. For \(n=d+1\)
the reflections in the hyperplanes bounding a simplex show that this can fail.
Now regard the \(n\) isometries as the images of a free basis of \(F_n\).
Theorem~\ref{euclidean}, one of our main results, shows that the
dimension bound disappears if we impose the hypothesis in every free basis.

\begin{result}[Euclidean fixed points]\label{euclidean}
Let \(F_n\), \(n\ge3\), act by isometries on a finite-dimensional
Euclidean space. If every proper free factor has a fixed point,
then \(F_n\) has a fixed point.
\end{result}

\begin{extensionremark}[Other targets and applications]
Theorem~\ref{euclidean} extends to every Riemannian symmetric space
of noncompact type. The proof follows essentially the same argument.
When a punctured sphere degenerates, the two sides of a long cylinder
have monodromy groups with fixed points. Joining these points by a
geodesic across the cylinder again gives an equivariant map whose
energy tends to zero as the cylinder length tends to infinity.
In the Euclidean proof we average with respect to Hodge volume.
In the symmetric-space proof we fix the surface, vary the character
in a positive-dimensional family, and use the Monge--Amp\`ere mass
of a regularized square root of the harmonic-map energy on that family.

We will give the proof in this generality in forthcoming joint work
with several collaborators on the Wiegold conjecture for algebraic groups
and Zariski redundancy. Among its consequences
are all the conjectures in Sections~4, 6 and~7 of the second author's
survey~\cite{G}. These include Zariski density of Nielsen orbits and
of the images of primitive elements, Zelmanov's conjecture on primitive
elements with torsion image, and the Platonov--Potapchik conjecture on
primitive elements with unipotent image. In a companion paper we will
deduce Wiegold's conjecture for finite simple groups of Lie type in
sufficiently large characteristic. More precisely, for each absolute
root system \(\Phi\) there is a bound \(p_0(\Phi)\) such that, for
every finite simple group \(G\) of that type over \(\mathbb F_{p^f}\)
with \(p>p_0(\Phi)\), the action of \(\Aut(F_n)\) on generating
\(n\)-tuples of \(G\) is transitive for every \(n\ge3\).

The fixed point conclusion also holds for isometric actions on the
reduced affine Bruhat--Tits building of an absolutely almost simple
group over a finite extension of \(\mathbb Q_p\). For general proper
\(\mathrm{CAT}(0)\) spaces the conclusion can fail. For every
\(n\ge3\) there is even an action of \(F_n\) on a proper
\(\mathrm{CAT}(-1)\) space for which every proper free factor has
finite image, yet \(F_n\) has no global fixed point.
\end{extensionremark}

It is essential to go beyond cyclic free factors. Recall the idea
of the second author's example in \cite[Example~6.1]{G}, where
each primitive element fixes a point but \(F_n\) has no global
fixed point. See Example~\ref{ex:primitive-fixed} for the construction
in every rank \(n\ge2\).

In cohomological terms, Theorem~\ref{euclidean} says that for every
finite-dimensional orthogonal \(F_n\)-module
\(V\), restriction to the proper free factors detects \(H^1(F_n,V)\).
Indeed, a cocycle gives the translation part of an affine action,
and a fixed point amounts to writing the cocycle as a coboundary.
For modules with finite image this follows from the pants homology
theorem of Boggi, Putman and Salter \cite{BPS}, as explained in
Section~\ref{sec:finite}.

Our first application of Theorem~\ref{euclidean} is to the
rigidity assertion in Theorem~\ref{finiteimages}. Along a
deformation satisfying \eqref{law}, the restriction to each proper
free factor varies only by conjugation, since its character takes
values in a finite set. Infinitesimally, Theorem~\ref{euclidean}
makes these conjugations compatible. This gives finiteness of the
character space. Finiteness of the image can then be deduced from
Hanany's theorem \cite[Theorem~1.2]{H}.

\paragraph{Hanany's work.}
This work was inspired by Liam Hanany's recent breakthrough on the
Formanek--Zelmanov--Lubotzky conjecture. Hanany proved that in every
finite-dimensional complex representation of \(\Aut(F_n)\), the
image of \(\operatorname{Inn}(F_n)\) is virtually unipotent
\cite[Theorem 1.2]{H}. We are grateful to Liam for sharing his
preprint with us.

We owe to Hanany the beautiful idea of using a degeneration of
punctured spheres to pass from information about proper free factors
to a conclusion about the whole free group. He realizes \(F_n\) as
the fundamental group of a sphere with \(n+1\) punctures and lets
one puncture move. When two punctures collide, the two pieces of
the degenerating sphere correspond to proper free factors. Hanany
uses a Shafarevich morphism of Bakker, Brunebarbe and Tsimerman
\cite{BBT} to complete his argument \cite[Sections~3--5]{H}.

In Section~\ref{sec:finite} we use the same degeneration to prove
Theorem~\ref{finiteimages}. After passing to a finite cover, the
monodromy is trivial on the normalization of each component of the
special fibre. To control loops that pass between irreducible
components, we apply a theorem of Lasell and Ramachandran
\cite[Theorem~1.1]{LR}. It gives finite monodromy on each connected
component of the special fibre. A nearby fibre lies in a neighbourhood that
retracts onto the special fibre, so its monodromy is finite as well.
Their proof uses Corlette's theory of equivariant harmonic maps to
symmetric spaces \cite{Corlette} and Gromov and Schoen's theory of
equivariant harmonic maps to Bruhat--Tits buildings \cite{GS}.

\paragraph{Averaging Hodge volumes.}
Suppose we are given an action as in Theorem~\ref{euclidean}.
After complexifying and taking summands we may assume that its
linear part is irreducible unitary.
When two punctures collide, the groups on the two sides fix points.
Join these points by a segment and traverse it at constant speed along
the long cylinder separating the two sides. The energy tends to zero.
This gives an upper bound for the squared Hodge norm of our cocycle.
The logarithm of the Hodge norm of a nonzero class is
subharmonic in the moving puncture. More generally, in
Lemma~\ref{psh} we write the Laplacian of the logarithm of the Hodge
volume of any independent family of classes as a sum of squares.
One would like to conclude by
the maximum principle. The difficulty is that on going around a loop
even the linear part of the action may have changed.

We average twice. First we take the real Zariski closure of all
unitary conjugates of the monodromy orbit of the linear representation. Its smooth
character space carries a Hodge volume depending on the moving
puncture. The total volume is single-valued. We show that its logarithm
is subharmonic and grows so slowly at the punctures that it is constant.
Equality in Jensen's inequality then shows that the volume
\emph{measure itself} is independent of the moving puncture.
Normalizing it gives a monodromy-invariant probability.

We can now average over the linear representations a second time.
For each we take the space of all cohomology classes vanishing on
proper free factors and measure the logarithmic change of its Hodge
volume. If this space is nonzero for our original representation,
a rank argument shows that it is nonzero almost everywhere.
The average is again single-valued and subharmonic, but now the
cylinder estimate forces it to tend to minus infinity at every
collision. This contradiction proves Theorem~\ref{euclidean}.

\paragraph{From finiteness to measure classification.}
Return to a triple \((a,b,c)\). Write \(H_{bc}=\overline{\langle b,c\rangle}\)
and \(\mathfrak h_{bc}=\Lie H_{bc}\), and similarly for the other
pairs. Nielsen moves allow us, in the orbit closure, to move \(a\)
anywhere in \(aH_{bc}\). What can this tell us about \(H_{ac}\)?
The crucial observation is that the common generator \(c\) allows
us to compare the two Lie algebras. At a generic triple we have
\[
       (1-\Ad(c))\mathfrak h_{bc}=(1-\Ad(c))\mathfrak h_{ac}.
\]
The proof is an elementary orthogonality argument. The same identity
holds almost surely for any invariant probability. In the first
case we obtain the requisite tangency by Baire's theorem, and in the
second by the density theorem for Haar measure on the cosets along
which we can move.

In general, let \(K\) be the closure of the image and let \(M_i\)
be the closed subgroup generated by all entries except the \(i\)-th.
In Section~5 we apply Theorem~\ref{euclidean} a second time, to an
endomorphism-valued cocycle which combines the above comparisons
in all free bases. A second application of the orthogonality argument
then shows that all the \(M_i\), in all bases, have the same identity
component. This common subgroup is normal in \(K\), and in the
quotient every proper free factor has finite image.
Theorem~\ref{finiteimages} makes the quotient finite. Thus \(K^\circ\subseteq M_i\)
for every \(i\) in every basis at the points under consideration.

For connected \(K\), the equality \(M_i=K\) was the starting point
of the Haar ergodicity argument in \cite{G08}, where it holds for
Haar almost every tuple. Here we prove it on a residual subset of
the orbit closure of \emph{every} dense representation and almost
surely for \emph{every} invariant probability on dense representations.
This gives the freedom to move each coordinate throughout \(K\).
For disconnected \(K\) the same argument gives this freedom within
each component, leaving only the finite orbit in the component group.

\paragraph{Acknowledgments.}
Several of the main ideas in this paper, including the averaging of
Hodge volumes and the comparison of Lie algebras, were developed in
the course of the second author's discussions with OpenAI's ChatGPT.
ChatGPT also contributed substantially to drafting and revising the
manuscript. We take full responsibility for its contents.

\section{Hodge norms on a punctured sphere}

Fix a set \(S\) of \(n\ge3\) points of \(\PP^1(\C)\). Put
\[
 B=\PP^1\setminus S,\qquad \Sigma_t=B\setminus\{t\},\quad t\in B.
\]
Over the universal cover \(\widetilde B\) we mark
\(\pi_1(\Sigma_t)\) by \(F_n\), up to inner automorphisms.
We usually denote a lifted parameter also by \(t\). The monodromy
acts by outer automorphisms preserving the conjugacy class of each
peripheral loop.

Let \(V\) be a real Euclidean space with orthogonal action \(R\) of
\(F_n\). A cocycle \(u\) defines the action \(z\mapsto R_wz+u(w)\)
of \(w\). Thus a subgroup \(A\) fixes \(z_A\) precisely when
\[
                 u(w)=(1-R_w)z_A\qquad(w\in A).
\]
Write \(P_R\) for the parabolic cohomology, the subspace of
\(H^1(F_n,V)\) consisting of classes trivial on the peripheral cyclic
groups. Equivalently, for the corresponding flat bundle on \(\Sigma_t\),
\[
 P_R=\im\big(H^1_c(\Sigma_t,V)\longrightarrow H^1(\Sigma_t,V)\big)
\]
by the exact sequence at the ends. Give it the Hodge norm
\[
 \|v\|_t^2=\inf_{\omega\in v}\int_{\Sigma_t}|\omega|^2 ,
\]
using smooth compactly supported closed representatives. Energy of
one-forms is conformally invariant. We use real norms and volumes
also for unitary coefficients, by restriction of scalars. The volume
of a list of vectors is the square root of its Gram determinant.

Write \(\D\) for the \(L^2\) closure of the compactly supported exact
forms \(d_\nabla f\), where \(f\) is allowed to be parallel near each
end. The closure of the representatives of a class is an affine
translate of \(\D\). Orthogonal projection therefore gives a unique
minimizer in this closure, depending linearly on the class.

To see that this defines a norm, let
\(j:H^1_c(\Sigma_t,V)\to H^1(\Sigma_t,V)\) be the natural map.
For compactly supported closed forms \(\alpha,\beta\), put
\[
 Q(j[\alpha],j[\beta])=\int_{\Sigma_t}\langle\alpha\wedge\beta\rangle,
\]
using the invariant inner product on \(V\). This is the Poincar\'e
duality pairing of \([\alpha]\) with \(j[\beta]\), so it factors
through \(j\) in the second variable and, by skew symmetry, also in
the first. Duality gives nondegeneracy on \(P_R\). Pairing with a
fixed \(\beta\) is bounded by Cauchy--Schwarz, so a class of zero
norm pairs trivially with every class and hence vanishes.

\begin{stepmark}\label{psh}
For independent \(v_1,\ldots,v_m\in P_R\), the logarithm of their
Hodge volume is subharmonic on \(\widetilde B\). Under a smooth
change of marked surface of quasiconformal dilatation \(K\), this
logarithm changes by at most \((m/2)\log K\) in absolute value.
\end{stepmark}
\begin{proof}
The last assertion follows by transporting representatives in both
directions, since squared norms change by factors between \(K^{-1}\)
and \(K\). For subharmonicity we compute the second variation of the
minimum energy directly.

Fix a parameter and call it \(0\) in a local coordinate. Move the
puncture by \(z\mapsto z+t\chi(z)\), where \(\chi\) is a real smooth
cutoff supported in a coordinate disk and equal to one near the
puncture. Pull everything back to the fixed surface. The norms are
locally equivalent, so the closed affine spaces over which we minimize
stay fixed. The new inner product on one-forms is
\(\langle G(t)\,\cdot\,,\cdot\,\rangle_0\), where in the disk
\(G(t)=(\det L)L^{-1}L^{-T}\) and \(L\) is the real derivative of the
change of variables. Outside the disk \(G(t)=I\).

Let \(J\) rotate one-forms by \(\pi/2\) and write \(t=x+iy\).
Put \(A=G_x(0)\) and \(\Delta=\partial_x^2+\partial_y^2\). Then
\[
             G_y(0)=JA,\qquad \Delta G(0)=2A^2.
\]
Indeed at a given point rotate the spatial and parameter axes together
so that \(\nabla\chi=(h,0)\). Then
\[
 G(t)=\begin{pmatrix}
 (1+hx)^{-1}&-hy/(1+hx)\\
 -hy/(1+hx)&1+hx+h^2y^2/(1+hx)
 \end{pmatrix}.
\]
Differentiation gives the identities in these axes. They persist under
rotation since \(J^2=-I\) and the square of every unit directional
derivative of \(G\) at zero is \(h^2I\).

Write \(w_i(t)\) for the minimizer representing \(v_i\). By a constant
change of basis we may assume that the \(w_i=w_i(0)\) are orthonormal.
Let \(W\) be their span and \(P_U\) orthogonal projection onto \(U\)
at zero. The orthogonality we need is
\[
 \D\perp J\D,\qquad W,JW\subset H=(\D\oplus J\D)^\perp .
\]
Indeed, for every compactly supported closed form \(\omega\),
Stokes' theorem gives
\(\int\langle d_\nabla f\wedge\omega\rangle
=\int d\langle f,\omega\rangle=0\).
Passing to limits gives \(\D,W\perp J\D\). Also \(W\perp\D\)
by minimality, and \(H\) is \(J\)-invariant.

The minimizer is characterized by
\[
 w_i(t)-w_i\in\D,\qquad P_\D G(t)w_i(t)=0.
\]
It depends smoothly on \(t\) since \(P_\D G(t)|_\D\) is close to the
identity in operator norm. Differentiating at zero gives
\[
 \partial_x w_i=-P_\D Aw_i,\qquad
 \partial_y w_i=-P_\D JAw_i .
\]
Let \(M(t)\) be the Gram matrix of the \(w_i(t)\). In the first
derivative only the variation of the metric contributes, since the
derivatives of the minimizers lie in \(\D\). Thus
\[
 \partial_x M_{ij}(t)=\langle G_x(t)w_i(t),w_j(t)\rangle_0
\]
and similarly for \(y\). Differentiating once more gives, at zero,
\begin{align*}
 \tr(\Delta M)
 &=2\sum_i\big(\|Aw_i\|^2-\|P_\D Aw_i\|^2-\|P_\D JAw_i\|^2\big)\\
 &=2\sum_i\|P_H Aw_i\|^2 .
\end{align*}
Since \(M(0)=I\), the Hodge volume \(\mathcal V(t)=\sqrt{\det M(t)}\)
satisfies
\[
  2\Delta\log\mathcal V=\tr(\Delta M)-\tr(M_x^2)-\tr(M_y^2).
\]
At zero, \(M_x\) and \(M_y\) have entries
\(\langle Aw_i,w_j\rangle_0\) and
\(-\langle Aw_i,Jw_j\rangle_0\), respectively. Thus the last two
traces are the sums of the squared lengths of the projections of
\(Aw_i\) onto \(W\) and \(JW\). Since both subspaces lie in \(H\),
\[
 2\Delta\log\mathcal V
 =\sum_i\left(\|P_{H\ominus W}Aw_i\|^2+
              \|P_{H\ominus JW}Aw_i\|^2\right)\ge0 .
\]
The initial parameter was arbitrary.
\end{proof}

\paragraph{Geometric interpretation.}
In Hodge-theoretic terms, the weight-one structure on \(P_R\) gives
a holomorphic period map to the Siegel space of complex structures
compatible with \(Q\). For the unitary case see
\cite[Proposition~3.5 and the discussion following it]{LLS}.
The logarithm of the volume of a fixed list of independent vectors
is geodesically convex on this space. Indeed, in a suitable frame
the metric along a geodesic is diagonal with exponential entries.
By Cauchy--Binet the Gram determinant is then a sum of exponentials
with nonnegative coefficients. Since the period map is harmonic,
pulling back this convex function gives a subharmonic function.
The calculation above gives the Laplacian directly.

\paragraph{Two estimates near a collision.}
In a coordinate centred at \(s\in S\), take the annulus
\(2|t|<|z|<\epsilon\), a cylinder of circumference one and length
\[
                   L=(2\pi)^{-1}\log(\epsilon/2|t|).
\]
On a slit neighbourhood choose a continuous marking. Comparison
with a fixed marked surface has dilatation \(O(L)\) as \(L\to\infty\).
Indeed keep the outside fixed, identify the inside by rescaling by
\(t\), and stretch a fixed cylinder linearly, interpolating the
bounded angular displacement. A fixed change of initial marking
costs only a constant factor. Also the \(k\)-th power of monodromy
about \(s\) has a representative of dilatation \(O(1+k^2)\) on a
fixed fibre. It is a Dehn twist to the \(k\)-th power, represented
by a shear on the cylinder. The interpolations may be smoothed
with the same bounds.

For classes trivial on both sides there is a much better estimate.
The two sides, based on the separating circle \(\delta\), give
\[
                   F_n=A*_{\langle\delta\rangle}A'.
\]
Both groups are proper free factors, of ranks \(2\) and \(n-1\).
The peripheral generators on either side extend to a basis by
taking all but one on the other side, with suitable arcs. If the
affine action of \(u\) fixes \(z_A,z_{A'}\) on the respective sides,
then
\begin{equation}\label{neck}
             \|[u]\|_t^2\le C\|z_A-z_{A'}\|^2/L .
\end{equation}
Indeed \(\delta\) fixes both points. Take the corresponding parallel
affine sections on the two sides and interpolate along the segment
on the cylinder, using a fixed smooth cutoff in the length coordinate
divided by \(L\). The covariant derivative represents the translation
class. Indeed a section lifts to an equivariant map \(f\), and the
period from \(p\) to \(wp\) is
\(u(w)+(R_w-1)f(p)\). The derivative is supported on the cylinder
and bounded by \(C\|z_A-z_{A'}\|/L\), giving \eqref{neck}. The splitting stays fixed in the slit
marking.

\section{An invariant volume on a space of characters}

Fix an irreducible unitary representation \(\rho_0:F_n\to\U(d)\).
Let \(\Gamma\le\Aut(F_n)\) be the inverse image of the monodromy
group in \(\operatorname{Out}(F_n)\). In \(\U(d)^n\) take the real
Zariski closure \(Z\) of all unitary conjugates of \(\Gamma\rho_0\).
It is invariant since word maps are real algebraic here. For each
peripheral loop the conjugacy class of its image is fixed throughout
\(Z\), as its characteristic polynomial is fixed.

Let \(Z_*\) be the irreducible representations in the smooth locus
of maximal dimension. This is a nonempty invariant open semialgebraic
manifold. Indeed irreducibility is open semialgebraic (use the
dimension of the commutant), and the defining orbit meets the smooth
locus on every maximal component by Zariski density. Since
\(\mathrm{PU}(d)\) acts freely, the quotient
\(X=Z_*/\mathrm{PU}(d)\) is a smooth manifold, say of dimension \(m\).

For \(v=\dot\rho\in T_\rho Z_*\), put
\[
             u_v(w)=\dot\rho(w)\rho(w)^{-1}\in\mathfrak u(d).
\]
Differentiating products gives the cocycle rule for \(R=\Ad\rho\).
Coboundaries are precisely infinitesimal conjugations. Since the
peripheral conjugacy classes are fixed, we get
\[
                       T_{[\rho]}X\hookrightarrow P_{\Ad\rho}.
\]
Pull back the Hodge metric, using the Hilbert--Schmidt inner product
on \(\mathfrak u(d)\). The resulting volume density \(dV_t\) on \(X\)
is independent of the representative by unitary invariance. In
dimension zero use counting measure.

\begin{stepmark}\label{invariant}
The density \(dV_t\) has finite positive mass. As a measure it is
independent of \(t\) and is \(\Gamma\)-invariant.
\end{stepmark}
\begin{proof}
We first check finiteness at a fixed marked surface. Uniformly in
\(\rho\in Z_*\) we have
\begin{equation}\label{core}
                     \|[u_v]\|_t\le C_t |v|,
\end{equation}
where \(|v|\) is the ambient tuple norm. Indeed \(u_v\) is bounded
by \(C_w|v|\) on any fixed word \(w\). At each end choose the fixed
point of its affine holonomy closest to zero. Its norm is \(O(|v|)\)
since the nonzero singular values of \(1-\Ad\rho(w)\) for the
peripheral word are fixed. Use the resulting parallel affine sections
near the punctures. On finitely many simply connected charts covering
a compact core choose parallel sections with initial value zero,
using fixed lifts. Glue by a fixed partition of unity. In flat frames
the changes on overlaps involve only finitely many words. Thus the
covariant derivative represents \([u_v]\), has compact support and
is bounded by \(C|v|\), proving \eqref{core}.

The norms used here and below are Borel in the representation and
the cocycle. To see this, the same construction for any parabolic
cocycle gives a Borel representative, taking minimum-norm solutions
of finite linear systems at the ends. To compute the norm one adds
\(d_\nabla f\) with \(f\) parallel sufficiently far out on each end.
A countable family suffices for the infimum. Use compact exhaustions
and countable dense smooth test families in local flat frames for
the compactly supported part, and cut off rational combinations of
measurable bases of parallel end sections for the rest.

Choose a bounded semialgebraic set meeting every conjugacy orbit in
\(Z_*\) once, for instance by lexicographic minima. It has dimension
\(m\) by the fibre dimension theorem. Stratify it into finitely many
smooth pieces. Their Euclidean volumes are finite by Crofton's formula
and semialgebraic uniform finiteness of generic sections. By the area
formula for projection to \(X\), the integral of \(dV_t\) is computed
on the \(m\)-dimensional pieces, where its pullback is bounded by
\eqref{core}. This proves finiteness, and positivity is immediate.

Write \(M(t)=\int_X dV_t\) and \(\mu_a=dV_a/M(a)\) at a fixed
parameter \(a\). Changing the marking by monodromy just relabels
the characters, so \(M\) descends to \(B\). By Jensen,
\begin{equation}\label{jensen}
 \log M(t)-\log M(a)
 \ \ge\ \int_X\log\frac{dV_t}{dV_a}\,d\mu_a .
\end{equation}
By Lemma~\ref{psh} the integrand is subharmonic in \(t\), vanishes
at \(a\), and is locally uniformly bounded by quasiconformal comparison.
Dominated convergence gives continuity of \(M\). Averaging on
circles about the arbitrary point \(a\) proves subharmonicity of
\(\log M\).

Near a puncture \(\log M(t)=O(1+\log L)\) by the cylinder comparison,
using two slit markings. Recall that a subharmonic function on \(B\)
with this upper bound is constant. Indeed the growth is
\(o(\log(1/|t|))\) in the local coordinate. Adding
\(\epsilon\log|t|\), applying the maximum principle on a punctured
disk and letting \(\epsilon\downarrow0\) gives a local upper bound.
Removability and compactness give the assertion.

Thus \(M\) is constant. The right hand side of \eqref{jensen} is
subharmonic on \(\widetilde B\), nonpositive and zero at \(a\), hence
identically zero. Strict concavity in Jensen gives \(dV_t/dV_a=1\)
almost everywhere for each \(t\). Equivariance under monodromy now
gives invariance of the measure.
\end{proof}

\section{Proof of the Euclidean fixed point theorem}

Put
\[
 E_\rho=\bigcap_A\ker\big(H^1(F_n,\C^d_\rho)
                         \longrightarrow H^1(A,\C^d_\rho)\big),
\]
where \(A\) runs over the proper free factors. Here the coefficients
are those of \(\rho\) itself, viewed as a real module. Since peripheral
loops are primitive, \(E_\rho\subset P_\rho\). It suffices to show
\(E_{\rho_0}=0\) for every irreducible unitary \(\rho_0\). Indeed
one can complexify an orthogonal module, take irreducible summands,
and take the real part of a fixed point.

Suppose \(E_{\rho_0}\ne0\). Use \(X\) from Section~2 with its
invariant probability \(\mu=dV_a/M(a)\). We claim
\[
                     r(\rho)=\dim_\R E_\rho\ge1
                     \quad\text{for }\mu\text{-almost every }[\rho].
\]
First restrict the intersection defining \(E_\rho\) to a finite list
of proper free factors \(A_1,\ldots,A_\ell\). Choose a basis
\((a_{ij})_j\) of each \(A_i\) and identify a cocycle \(u\) with its
values on a fixed basis of \(F_n\). Write
\[
 B_i z=\big((1-\rho(a_{ij}))z\big)_j
\]
and let \(B_0\) be the analogous coboundary map for \(F_n\).
The condition that \(z_i\) be a fixed point for \(A_i\), for each
\(i\), says that \((u,z_1,\ldots,z_\ell)\) lies in the kernel of
\[
 T(u,z_1,\ldots,z_\ell)
       =\big((u(a_{ij}))_j-B_i z_i\big)_{i=1}^\ell .
\]
Projecting \(\ker T\) to the cocycle coordinate has kernel
\(\bigoplus_{i=1}^\ell\ker B_i\). The image contains all global
coboundaries. Thus the finite intersection in cohomology has real
dimension
\[
       \dim\ker T-\sum_{i=1}^\ell\dim\ker B_i-\operatorname{rank}B_0 .
\]

All these matrices have real polynomial entries in the tuple \(\rho\),
by the cocycle rule and unitarity. On each irreducible component of
\(Z\) their ranks are simultaneously constant outside a proper
algebraic subset. This open set meets the defining family of unitary
conjugates of \(\Gamma\rho_0\), by Zariski density. At every point of
that family \(E_\rho\ne0\), since automorphisms permute the proper
free factors. Hence the finite intersection has positive dimension
throughout the open set.

The exceptional rank loci are invariant under conjugation and null
on \(Z_*\). By local product charts their images in \(X\) are
\(\mu\)-null. Enumerate the proper free factors and apply the above
argument to every initial segment. Almost everywhere we obtain a
decreasing sequence of nonzero subspaces. By finite dimensionality
it stabilizes at \(E_\rho\), proving the claim. The same description
by successive kernels and projections gives measurability of these
subspaces.

For a real basis of \(E_\rho\) let \(J_\rho(t)\) be its Hodge volume
(with value one in dimension zero).
Only ratios for the same basis will occur, so they are intrinsic to
the character. On \(\widetilde B\) put
\[
                 F(t)=\int_X\log\frac{J_\rho(t)}{J_\rho(a)}\,d\mu .
\]
This is continuous and subharmonic by Lemma~\ref{psh}, since
\(r(\rho)\le 2nd\) and quasiconformal comparison bounds the integrand
locally uniformly. For a deck transformation \(\gamma\), the ratio at \(\gamma t,\gamma a\)
is the ratio at \(t,a\) for the relabelled character, since the change
of basis in \(E_\rho\) cancels. Invariance of \(\mu\) therefore gives
\[
                F(\gamma t)-F(\gamma a)=F(t)-F(a).
\]
Thus the additive periods \(F(\gamma a)-F(a)\) form a homomorphism.
For a loop about a puncture, the period of its \(k\)-th power is
\(O(\log(2+|k|))\) by the twist estimate in Section~1. Hence its
period is zero. Such loops generate, so \(F\) descends to \(B\).
As before, \(F=O(1+\log L)\) at the punctures and is therefore
constant, equal to zero.

But in a slit marking at a collision each basis vector of \(E_\rho\)
is trivial on both sides of the separating circle. By \eqref{neck}
and Hadamard's inequality,
\[
            J_\rho(t)/J_\rho(a)\le C_\rho L^{-r(\rho)/2}.
\]
No integrability of \(C_\rho\) is needed. Divide the logarithm by
\(\log L\). The resulting functions are uniformly bounded for large
\(L\) by quasiconformal comparison. Thus along a radius, by Fatou,
\[
       0=\limsup\frac{F(t)}{\log L}
         \le -\tfrac12\int_X r(\rho)\,d\mu<0 .
\]
This contradiction proves Theorem~\ref{euclidean}.
\hfill\(\square\)

\begin{example}[Fixed points for primitive elements]\label{ex:primitive-fixed}
We return to the second author's construction in \cite[Example~6.1]{G}.
For every \(n\ge2\) we shall construct a Euclidean action of \(F_n\)
in which every primitive element has a unique fixed point and acts
with finite order, yet \(F_n\) has no global fixed point.

The construction in \cite{G} starts with a finite group acting freely
on a sphere. For our purpose it suffices that the image of each
primitive element have no fixed point on the sphere. To achieve this
in every rank, fix a prime \(p\). Malestein and Putman
\cite[proof of Theorem~D]{MP} construct a finite quotient of \(F_n\)
and a nonzero linear representation of this quotient such that
whenever \(w\) has nonzero image in \(H_1(F_n,\mathbb F_p)\), it
fixes no nonzero vector. This applies to every primitive \(w\), since
it belongs to a free basis. Passing to a real representation and
averaging an inner product over the finite group, we obtain
\(R:F_n\to O(d)\) with \(I-R(w)\) invertible for every primitive \(w\).

Fix a free basis \(x_1,\ldots,x_n\) and choose distinct points
\(p_1,\ldots,p_n\in\R^d\). Let \(x_i\) act by
\[
                  z\longmapsto p_i+R(x_i)(z-p_i).
\]
Each \(x_i\) fixes only \(p_i\), so there is no common fixed point.
On the other hand, if a primitive word \(w\) acts by
\(z\mapsto R(w)z+b(w)\), its unique fixed point is
\((I-R(w))^{-1}b(w)\). Taking this point as origin, \(w\) acts by
\(R(w)\), which has finite order.
\end{example}

For \(n=2\) every nontrivial proper free factor is cyclic, so this
example also explains the rank assumption in Theorem~\ref{euclidean}.
There is a simple planar example in this case. Take two rotations
about distinct centres whose angles, together with \(2\pi\), are
rationally independent. By abelianization every primitive word has
nontrivial rotational part and hence fixes a point.

Finally, checking only the free factors generated by proper subsets
of a single basis would not suffice. For \(F_3\), take the reflections
in the sides of a triangle. They have fixed points in pairs but no
common fixed point.

\section{From fixed points to finite image}\label{sec:finite}

We prove Theorem~\ref{finiteimages}. If \(\rho\) has finite image on
every proper free factor, Selberg's lemma gives \eqref{law}, taking
\(b\) to be the finite index of a torsion-free normal subgroup of
\(\rho(F_n)\). Conversely, under \eqref{law} each proper factor image
meets this subgroup trivially and is therefore finite.
Fix \(n,d,b\). The locus in \(\U(d)^n\) defined by \eqref{law} is
real algebraic by Noetherianity. Along any smooth path in this locus
the restriction to each proper free factor varies by conjugation.
Indeed the trace of every word in the factor is continuous and takes
only finitely many values, since all eigenvalues are \(b\)-th roots
of unity. Unitary representations with the same character are conjugate.

As in Section~2, the velocity of the path gives a cocycle with values
in \(\mathfrak u(d)\) under \(\Ad\rho\). Its restriction to each proper
free factor is a coboundary, by tangency to the corresponding compact
conjugacy orbit. By Theorem~\ref{euclidean} the velocity itself is
tangent to simultaneous conjugation. Thus all word traces have zero
derivative along the path. By semialgebraicity there are only finitely many connected
components and any two points in one are joined by a piecewise smooth
path. Hence the character is constant on each component. This proves finiteness up to conjugacy, including
for reducible representations.

The remaining step also follows by applying Hanany's theorem
\cite[Theorem~1.2]{H} to the action on the algebra \(W\) below.
We give a geometric proof using Hanany's degeneration
\cite[Sections~3--5]{H} and the theorem of Lasell and Ramachandran
\cite[Theorem~1.1]{LR}. In the proof of their local boundedness lemma
\cite[Lemma~2.1]{LR}, Lasell and Ramachandran apply Corlette
\cite{Corlette} at the Archimedean places and Gromov--Schoen
\cite{GS} at the non-Archimedean places.

\paragraph{The linear action.}
Take the finite \(\A\)-orbit of an irreducible character satisfying
\eqref{law}, and let \(\rho_1,\ldots,\rho_k\) be representatives. Put
\[
 W=\C[F_n]\big/\bigcap_{i=1}^k\ker\big(\rho_i:\C[F_n]\to M_d(\C)\big).
\]
This is a finite-dimensional algebra with a linear action of
\(\A\), since the ideal is invariant. The action is unitary for the
sum of Hilbert--Schmidt inner products from the matrix factors.
Indeed each automorphism permutes these evaluations up to unitary
conjugacy. On inner automorphisms the action on each matrix projection
is conjugation by \(\rho_i\).

Consider the smooth surface
\[
 Y=\{(z,t)\in B\times B:z\ne t\}\longrightarrow B .
\]
Since \(B\) is aspherical, the fibre group \(F_n\) injects into
\(\pi_1Y\) as a normal subgroup. Conjugation on it gives a map
\(\pi_1Y\to\A\) restricting to the inner action on the fibre.
Use this map to make \(W\) a unitary local system on \(Y\).

\paragraph{Boundary monodromy.}
Blow up \(\PP^1_z\times\PP^1_t\) at the points \((s,s)\), \(s\in S\).
This gives a smooth projective compactification \(\overline Y\)
with simple normal crossing boundary. A horizontal boundary meridian
is peripheral in the fibre and acts with finite order by \eqref{law}.
Over each \(s\) the two vertical components correspond to the two
sides \(A,A'\) of the separating circle. We claim the punctured tube
over the smooth open part of \emph{each} vertical component has finite
monodromy.

For the strict transform, keep \(z\) on the outside and circle \(t\)
once around \(s\). This meridian acts on the based fibre group by
a Dehn twist about \(\delta\). It fixes the outside subgroup pointwise
and conjugates the inside subgroup by \(\delta^{\pm1}\), as is seen by
following an arc across the annulus. For the exceptional component
take \(z-s=c(t-s)\) in local coordinates, with \(c\ne0,1\).
Here the basepoint travels with the inside disk. The same twist now
fixes the inside subgroup and conjugates the outside one by
\(\delta^{\mp1}\). Equivalently, with compatible basepoints the two
lifts differ by the fibre loop around the colliding pair
\cite[Lemma 3.8]{H}. Since \(\rho_i(\delta)^b=1\) for every \(i\),
the \(b\)-th power of either based twist acts trivially on \(W\).
Indeed its evaluations on every group element agree with the original
ones, since the two side groups generate \(F_n\).

A punctured tube over the component with the crossing points removed
is a punctured normal disk bundle. Its meridian is central. Generators
of the base lift to loops on the corresponding side of a nearby smooth
fibre. Explicitly, take loops in a compact core of the punctured
component and push them to a fixed nearby value of \(t\), using \(z\)
on the outside and the rescaled coordinate \((z-s)/(t-s)\) on the
inside. Together with the meridian these generate the tube group.
The side subgroup acts through the product of the finite groups
\(\rho_i(A)\), respectively \(\rho_i(A')\), by conjugation.
This proves the claim.

\paragraph{Monodromy on the special and nearby fibres.}
By Selberg's lemma pass to a connected finite \'etale cover \(Y_1\)
on which the image of the local system is torsion-free. Normalize
\(\overline Y\) in this cover and resolve, keeping \(Y_1\) open,
to get a smooth projective surface \(Z\) mapping to \(\overline Y\)
with normal crossing boundary upstairs. The system extends to \(Z\).
Indeed a small boundary polydisk downstairs has finite local image,
generated by one meridian or two commuting finite-order meridians.
Every boundary meridian upstairs maps into such a local group and
therefore acts trivially. These meridians normally generate the kernel
of \(\pi_1Y_1\to\pi_1 Z\).

Furthermore the extended system has trivial monodromy on the
normalization of every component above a special fibre \(t=s\).
For a component mapping onto a vertical component downstairs, represent
loops away from crossings and from the inverse images of crossings.
Push each loop slightly into \(Y_1\) in its normal direction. Its image
lies in the punctured tube just considered, so its monodromy is trivial
by torsion-freeness. For a component mapping to a point use a small
boundary polydisk instead. This also treats resolution curves.

Let \(D\) be a connected component of the reduced fibre over \(s\).
Apply Lasell--Ramachandran \cite[Theorem~1.1]{LR} to the morphism
from the disjoint union of the normalizations of its irreducible
components to \(Z\), with image \(D\). The local system is trivial
on each normalization, so the semisimplification of its monodromy
on \(\pi_1(D)\) has finite image. The restriction to \(\pi_1(D)\)
is unitary and hence already semisimple. Its image is therefore finite,
and torsion-freeness makes it trivial.

Take disjoint open neighbourhoods of these connected components, each
deformation retracting onto its component. Such neighbourhoods exist
by triangulating \(Z\) compatibly with the reduced fibre. Since
\(Z\to\PP^1_t\) is proper, the image of the complement of their union
is closed and misses \(s\). Thus each connected component of a
sufficiently nearby smooth fibre lies in one of the neighbourhoods
and has trivial monodromy. The intersection of this nearby fibre with
\(Y_1\) is a finite \'etale cover of \(\Sigma_t\). Choosing one
connected component of this cover gives a finite-index subgroup of
\(F_n=\pi_1(\Sigma_t)\) acting trivially on \(W\). Thus the action
of \(F_n\) on \(W\) has finite image.

Finally each matrix projection of \(W\) is the full matrix algebra by
irreducibility. Thus each \(\rho_i\) has finite projective image.
Its determinant has finite image by \eqref{law} on the generators.
The scalar kernel is consequently finite too. This proves
Theorem~\ref{finiteimages}, including the assertion for reducible
representations by orthogonal direct sum.
\hfill\(\square\)

\paragraph{A consequence for separable elements.}
Write \(\mathcal S\) for the union of the proper free factors.
For any finite-index normal subgroup \(N\lhd F_n\), every homomorphism
\[
          N/\langle N\cap\mathcal S\rangle\longrightarrow K
\]
to a compact Lie group has finite image. Indeed embed \(K\) in a
unitary group and induce the representation of \(N\) to \(F_n\).
On each proper factor \(A\), the subgroup \(A\cap N\) acts trivially
on every summand by conjugacy invariance of \(\mathcal S\).
Now apply Theorem~\ref{finiteimages} and restrict back to the original
summand. This gives a unitary consequence related to Eastham's
separable-generation question \cite[Question 1.1]{E}.

Here is the relation between Theorem~\ref{euclidean} and
Boggi--Putman--Salter \cite[Theorem D and Remark 1.5]{BPS}.
Their result implies that \(N\cap\mathcal S\) spans \(H_1(N,\R)\).
Indeed realize \(F_n\) on the punctured sphere of Section~1 and
apply their pants homology theorem to the cover corresponding to
\(N\). Each embedded pair of pants maps into a proper free factor
on fundamental groups. If every complementary disk contains a
puncture, one contains at least two. Cutting off that disk gives
a proper free factor as in Section~1. If a disk is unpunctured the
image is cyclic, generated by a simple loop, or trivial.

Now if the linear part of an affine action as in Theorem~\ref{euclidean}
has finite image, take \(N\) to be its kernel. The translation part
on \(N\) is additive and vanishes on \(N\cap\mathcal S\), since a
translation with a fixed point is trivial. Thus it vanishes on \(N\)
and averaging over the finite quotient gives a fixed point.

\section{Compatibility of the Lie algebras}

We return to Theorem~\ref{main}. Throughout this section \(K\) is an arbitrary compact Lie group. Fix an invariant inner product on \(\g=\Lie K\). For a closed subgroup
\(H\le K\), put
\[
 C_s(H)=\bigcup_{u\in K}(uHu^{-1})^s\subset K^s .
\]
This is compact. We will use two facts about closed subgroups.

\begin{lemma}\label{geometry}
There are countably many conjugacy classes of closed subgroups of \(K\).
At a tuple \((h_1,\ldots,h_s)\) generating \(H\) topologically,
\(C_s(H)\) is locally an embedded submanifold. In left trivializations
its tangent space consists of the vectors
\[
 \big(Y_l+(\Ad(h_l)^{-1}-1)Z\big)_{l=1}^s,
 \qquad Y_l\in\h=\Lie H,\quad Z\in\h^\perp .
\]
\end{lemma}
\begin{proof}
For the first assertion, any subgroup sufficiently close to \(H\)
in the Hausdorff metric is conjugate into \(H\). Indeed its orbit of
\(eH\) in \(K/H\) lies in a small ball for an invariant metric and has
a fixed centre of mass. To see this, average squared distance to the
orbit against Haar probability. The minimum lies in a slightly larger
ball by the triangle inequality and is unique there by strict convexity
for sufficiently small balls. Inclusion of compact Lie groups of the
same dimension and the same number of components is equality.
Within each such stratum the conjugacy classes are therefore open.
The space of compact subsets is second countable, giving countability.

For the second assertion, map \(K\times_{N_K(H)}H^s\) to \(K^s\) by
simultaneous conjugation. The indicated tuple has just one preimage,
since \(H\subset uHu^{-1}\) implies equality. Before quotienting, the
differential has the displayed form with unrestricted \(Z\). Its
\(\h\)-part can be absorbed in the \(Y_l\). In the kernel, the
\(\h^\perp\)-part of \(Z\) is fixed by every \(h_l\), hence centralizes
\(H\). Thus \(Z\) belongs to the Lie algebra of the normalizer and
the kernel consists precisely of the directions quotiented out.
The quotient map to \(K^s\) is therefore an immersion at the given preimage and embeds a neighbourhood of it. Compactness of the
source and uniqueness of the preimage exclude any other sheets nearby.
\end{proof}

For a dense representation \(\sigma\) and an ordered basis
\(x=(x_1,\ldots,x_n)\) write
\[
 g_i=\sigma(x_i),\quad R_w=\Ad\sigma(w),\quad R_i=R_{x_i},\qquad
 F^i=\langle x_l:l\ne i\rangle,\quad M_i=\overline{\sigma(F^i)} .
\]
Let \(P_i\) be orthogonal projection onto \(\m_i=\Lie M_i\).
Consider the following condition in \emph{every} basis. For \(i\ne j\)
and \(X\in\m_i\), vary \(g_i\) to \(g_i\exp(tX)\), keeping the other
entries fixed. On omitting \(j\), require that the resulting velocity
belong to
\begin{equation}\label{tan}
 T_{(g_l)_{l\ne j}}C_{n-1}(M_j).
\end{equation}
We call this the tangency condition. The next section explains why it
holds generically in the two settings of interest.

\begin{lemma}[Compatibility of omissions]\label{glue}
Suppose that a dense tuple satisfies the tangency condition in every
basis. Then in every basis and for every \(i\),
\[
                          K^\circ\subseteq M_i .
\]
\end{lemma}
\begin{proof}

We will show that all the \(\m_i\) coincide, even as the basis varies.
Theorem~\ref{finiteimages} will then give the conclusion by passing
to the quotient by the common identity component.

\emph{Comparing two omissions.}
Fix \(i\ne j\). By Lemma~\ref{geometry}, for \(X\in\m_i\) there is \(Z\in\m_j^\perp\)
such that
\begin{equation}\label{vel}
 (1-P_j)X=(R_i^{-1}-1)Z,\qquad R_lZ=Z\quad(l\ne i,j).
\end{equation}
Fix \(k\ne i,j\) and take \(X\in(1-R_k)\m_i\subset\m_i\).
Since \(P_j\) commutes with \(R_k\), the vector \(Y=(1-P_j)X\)
is perpendicular to the fixed space of \(R_k\), in particular to \(Z\).
But \(Z+Y=R_i^{-1}Z\) has the same length as \(Z\). Hence \(Y=0\).
We have proved
\[
 (1-R_k)\m_i\subset\m_j\cap\im(1-R_k)=(1-R_k)\m_j .
\]
The equality uses the orthogonal \(R_k\)-invariant splitting given by
\(P_j\). Interchanging \(i,j\) gives equality throughout. On
\(\im(1-R_k)\) both projections are thus the orthogonal projection
onto the same space. It follows that
\begin{equation}\label{Bk}
 B_k=(1-R_k)P_i=P_i(1-R_k)\qquad(i\ne k)
\end{equation}
is independent of the omission.

\emph{A single Euclidean action.}
On \(\End(\g)\), with its Hilbert--Schmidt metric, let \(x_k\) act by
\[
                       T\longmapsto R_k T+B_k .
\]
By \eqref{Bk} this is the isometry with linear part given by left
multiplication by \(R_k\) and fixing \(P_i\) for any \(i\ne k\).
Freeness gives an action of \(F_n\), and \(F^i\) fixes \(P_i\).

This prescription gives the same action in every basis.
Indeed, replace \(x_k\) by \(x_kx_l\). Choose \(i\ne k,l\).
The subgroup \(F^i\) is unchanged and contains both letters, so the
product still fixes \(P_i\). For each unchanged generator use \(P_k\),
since \(F^k\) is unchanged as well. Inversions and permutations are
immediate. The assertion follows by Nielsen generation.

Thus every proper free factor has a fixed point. By
Theorem~\ref{euclidean} there is a common fixed point \(P\). Choose
the unique one of least norm. Then \(P\) commutes with \(\Ad K\).
Indeed, conjugating the basis by \(w\in F_n\) conjugates all \(R_k\)
and \(P_i\) by \(R_w\). Hence \(R_w P R_w^{-1}\) is a fixed point for
the same action, of the same norm. Now use uniqueness and density.
In every basis we have
\begin{equation}\label{common}
             (1-R_k)P=(1-R_k)P_i\qquad(i\ne k).
\end{equation}

\emph{Directions common to all the subgroups.}
We use the following simple consequence of \eqref{vel}:
\begin{equation}\label{test}
 X\in\m_i,\quad (R_i-1)X\in\m_j
       \quad\Longrightarrow\quad X\in\m_j\qquad(i\ne j).
\end{equation}
Indeed, taking the inner product of \eqref{vel} with \(X\) gives
\[
       \|(1-P_j)X\|^2=\langle Z,(R_i-1)X\rangle=0 ,
\]
since \(Z\perp\m_j\).

Put \(W=\im P\). By \eqref{common}, \((R_i-1)W\subseteq\m_j\)
whenever \(j\ne i\). Applying \eqref{test} to \(X\in W\cap\m_i\)
shows that the spaces \(W\cap\m_i\) coincide.
Their common value persists
under every Nielsen move, since at least one of the subgroups is
unchanged up to reindexing.

Let \(N\) be the intersection of all \(M_i\) in all bases. It is
closed and normal in \(K\), since conjugation by the dense image
permutes the family. Its Lie algebra \(\mathfrak n\) contains the
common space just found. For \(k\ne i\), commutation and
\eqref{common} now give
\[
            (1-R_k)\m_i=(1-R_k)W
                    \subseteq W\cap\m_i\subseteq\mathfrak n .
\]

\emph{Passing to the quotient.}
Write \(q:K\to Q=K/N\). The last inclusion says that
\(q(M_i)^\circ\) is fixed under conjugation by every \(q(g_k)\),
\(k\ne i\). Thus it is central in \(q(M_i)\).
In fact it is central in \(Q\). To see this, any two generators
belong to some \(M_i\), so the identity component of each cyclic
closure \(\overline{\langle q(g_k)\rangle}\) commutes with every
generator. Hence all generators have finite order modulo \(Z(Q)\).
The image of \(q(M_i)\) modulo \(Z(Q)\) has centre of finite index,
so its derived group is finite by Schur's theorem. Its abelianization
is finite too, being topologically generated by finitely many torsion
elements. This proves the claim.

\emph{Equality of the Lie algebras.}
In particular, even the omitted generator \(q(g_i)\) centralizes
\(q(M_i)^\circ\). Hence \((R_i-1)\m_i\subseteq\mathfrak n\subseteq
\m_j\) for every \(j\). Applying \eqref{test} once more, now to
every \(X\in\m_i\), gives \(\m_i=\m_j\).
As before, this equality extends
across all bases by Nielsen moves.

Consequently all \(M_i\) have the same identity component, contained
in \(N\). Every proper free factor therefore has finite image in \(Q\).
Embedding \(Q\) in a unitary group and applying
Theorem~\ref{finiteimages}, we conclude that \(Q\) is finite by
density. Hence \(K^\circ\subseteq N\), as required.
\end{proof}

\section{Orbit closures and invariant probabilities}

We apply the two preceding lemmas with \(K\) equal to the closure of
the image. For measures this reduction is justified by ergodicity.
Indeed the map \(\rho\mapsto\overline{\rho(F_n)}\) into the space of
closed subsets of \(G\) is Borel and invariant. Meeting an open set
is tested on countably many words. Hence for an ergodic probability
the closed subgroup is almost surely constant, as is the finite Nielsen
orbit in its component group.

\paragraph{Orbit closures.}
Let \(\rho\) be dense in \(K\) and put \(Y=\overline{\A\rho}\)
inside \(K^n\).
In \(Y\), for every basis and every omission, consider the closed
conditions that the corresponding subtuple lie in \(C_{n-1}(H)\).
Include also the conditions for the full tuple and \(C_n(H)\).
Here \(H\) runs through representatives of the conjugacy classes
of closed subgroups of \(K\). By Lemma~\ref{geometry} these conditions
form a countable family. Discard their
relative boundaries. At each remaining point \(\sigma\) the full
tuple generates \(K\) densely. Indeed, applying the condition for
its actual closure, a relative neighbourhood satisfies the same
containment, and that neighbourhood meets \(\A\rho\).

For any tuple in \(Y\) one may right multiply its \(i\)-th entry by
any element of \(M_i\) and stay in \(Y\). This follows by approximating
the multiplier by words in the other entries, each giving a Nielsen
move. At a remaining point the containment in \(C_{n-1}(M_j)\) holds
in a relative neighbourhood for each omission \(j\). Applying this
to the paths just described gives \eqref{tan} in every basis.

The remaining points are dense by Baire. At every such point
Lemma~\ref{glue} gives \(K^\circ\subseteq M_i\) for every \(i\).
Hence we can replace any one entry by any point of its component.
For each fixed right translation by an element of
\(K^\circ\) this extends by continuity to all of \(Y\). Thus \(Y\)
is saturated over the component tuples it meets. Its projection is
precisely the finite orbit of \(\pi_K(\rho)\), proving the orbit
assertion.

\paragraph{Probabilities.}
Let \(\mu\) be any invariant probability on \(K^n\) giving full mass
to dense representations. We first verify tangency almost surely.

As for the full image, the closure of a factor image is a Borel map
to the space of compact subsets. Conjugacy classes there are compact.

Fix a basis and \(i\). Conditional on the other entries, the law of
\(g_i\) is invariant under right translations by \(M_i\), almost surely.
Indeed invariance under each word follows from the corresponding
Nielsen move, and one passes to the closure by continuity.

Fix \(j\ne i\). On each right-translation orbit \(g_i M_i\), partition
the variable entry according to the conjugacy class of \(M_j\).
There are countably many Borel pieces. At Haar-almost every point on
this coset the piece containing it has density one there. At such a
point the derivative of variation along the coset satisfies
\eqref{tan}. Indeed the subtuple lies in \(C_{n-1}(M_j)\) on the
whole piece. A smooth local defining function for this submanifold,
pulled back to the coset, vanishes on a set of density one and hence
has zero differential there. Lemma~\ref{geometry} gives the submanifold assertion there, since
the subtuple generates \(M_j\) topologically by definition.

The condition is measurable. For instance \(\Lie H\) is specified
by \(\exp(tX)\in H\) for all rational \(t\), giving Borel orthogonal
projections (intersect the closed graph with compact balls). Formula
\eqref{vel} then tests tangency by a finite-dimensional linear system.
Averaging the conditional law over right translation by Haar on
\(M_i\) leaves it unchanged. Fubini therefore gives the tangency
condition almost surely. Intersect over all bases and indices.

Lemma~\ref{glue} now gives \(K^\circ\subseteq M_i\) almost surely.
The conditional law of each entry given the others is therefore
invariant under right translation by \(K^\circ\). It follows that
\(\mu\) is invariant under right translation by \((K^\circ)^n\).

Thus \(\mu\) is the Haar lift of its distribution on component tuples.
When the latter is supported on a single Nielsen orbit it must be
uniform there, proving the asserted form of every ergodic probability.

\paragraph{Realization and ergodicity.}
Conversely fix a closed subgroup \(H\le G\) and a Nielsen orbit
\(\mathcal O\) of generating tuples in \(H/H^\circ\).
Product Haar on \(H^n\) is invariant under Nielsen moves, as is the
union \(Y(H,\mathcal O)\). We claim that \(\nu_{H,\mathcal O}\)
gives full mass to dense representations into \(H\).

Indeed a proper closed subgroup \(J<H\) meeting every component
has smaller dimension than \(H\). The union of the conjugates of
\(J^n\) in \(H^n\) is the smooth image of
\(H\times_{N_H(J)}J^n\), of dimension at most
\[
                 \dim H+(n-1)\dim J<n\dim H .
\]
It is Haar null. By Lemma~\ref{geometry} countably many such sets
suffice. Any tuple in the prescribed fibres generates a subgroup
meeting every component, which proves the claim.

The probability just obtained is ergodic. Otherwise restriction to
an invariant set of intermediate mass and renormalization would give
another invariant probability, still dense in \(H\) almost surely and
projecting onto the same single component orbit. We proved uniqueness
of such a probability above. Its parameters can be read off from
almost any tuple. This proves Theorem~\ref{main}.
\hfill\(\square\)

\paragraph{Proof of Corollary~\ref{characters}.}
For a dense representation the first assertion follows immediately
from Theorem~\ref{main}. Its orbit closure in \(G^n\) has dimension
\(n\dim G\), whereas a finite union of conjugacy classes is closed and
has dimension at most \(\dim G\).

For the general assertion, a finite-image representation has finite
Nielsen orbit already before taking characters. Conversely suppose
the orbit of \(\rho\) is finite modulo conjugation, and put
\(H=\overline{\rho(F_n)}\). Every representation in \(\A\rho\)
has image closure exactly \(H\). Hence any element of \(G\) conjugating
two of them normalizes \(H\). By compactness \(\overline{\A\rho}\)
lies in a finite union of \(N_G(H)\)-orbits.

These conjugation orbits have dimension at most \(\dim H\). Indeed,
with respect to an invariant inner product, a vector in
\(\Lie N_G(H)\) perpendicular to \(\Lie H\) is fixed by \(H\).
For \(h\in H\), its difference with its \(\Ad(h)\)-translate belongs
to \(\Lie H\) by differentiating the normalizer condition, and is
also perpendicular to \(\Lie H\). But Theorem~\ref{main} gives an
orbit closure of dimension \(n\dim H\). Thus \(\dim H=0\).
Finally an atom of an invariant probability has finite orbit since
all its translates have the same positive mass.
For nontrivial compact connected semisimple \(G\), the no-finite-orbit
conclusion also holds on \(\operatorname{Epi}(F_n,G)/\Aut(G)\), since
the group of continuous outer automorphisms of \(G\) is finite.
\hfill\(\square\)

\paragraph{Remark.}
As Liam Hanany pointed out to us, Corollary~\ref{characters} also
follows directly from his theorem \cite[Theorem 1.2]{H}. Indeed,
embed \(G\) in a unitary group. If the conjugacy class of \(\rho\)
has finite Nielsen orbit, then so does the character of each
irreducible summand \(\sigma\). Applying Hanany's theorem to the
unitary action on the algebra \(W\) constructed from this orbit in
Section~4 gives finiteness of the projective image of \(\sigma\).
Since \(\det\sigma\) also has finite Nielsen orbit, the Nielsen
transformations \(x_i\mapsto x_i x_j^k\), \(i\ne j\), show that
each \(\det\sigma(x_j)\) is a root of unity. Thus \(\sigma\), and
hence \(\rho\), has finite image.

In fact all ergodic invariant probabilities on the character variety are the
pushforwards of those in Theorem~\ref{main}. To see exhaustiveness,
lift a probability by putting the unique invariant probability on
each compact conjugacy orbit. This kernel is continuous on continuous
test functions by Haar averaging, and is Nielsen equivariant.
For an ergodic probability downstairs, almost every component of
the ergodic decomposition of this lift projects to the original
probability by extremality.

\section{Redundancy and the torus quotient}

Let \(G\) be connected. By Theorem~\ref{main} the orbit of every
dense representation is dense in \(G^n\). Projection to one entry
shows in particular that the primitive images are dense in \(G\).

\paragraph{Dense generation.}
We recall two elementary facts for compact connected semisimple \(K\).
There are dense generating pairs, and dense generation in \(K^s\)
is a real Zariski open condition. For the first fact one may take a
dense generator of a maximal torus and an element \(u\) such that
the torus and its \(u\)-conjugate generate \(K\). Indeed, choose \(u\)
so that the conjugate of a regular toral vector has nonzero component
in every complex root space. Each nonvanishing condition is generic
since the adjoint orbit spans the Lie algebra. Bracketing with the
torus separates the root spaces.

For the second fact, use an orthogonal algebraic model of \(K\).
Require that the adjoint matrices of words span the same associative
algebra as \(\Ad K\). This is open by minors, and words of length at
most \((\dim\g)^2\) suffice by stabilization of the span.
Then the Lie algebra of the closure is \(K\)-invariant, hence a sum
of ideals. It suffices to require infinitude in each simple projection.
In the presence of the span condition each projected closure is
finite or full. Jordan's theorem gives a fixed \(m\) such that all
finite subgroups in these projections satisfy
\([a^m,b^m]=1\). The full groups violate this law since powers are
surjective. Existence of two words violating it in each projection
is Zariski open. This proves the assertion, as in \cite[Lemma 4.4]{G}.
In particular dense generation has full Haar measure for \(s\ge2\).

Thus if the target is semisimple the orbit of every dense representation
meets the open set where the first two entries generate densely.
For the general case put
\[
                   S=\Ad G,\qquad T=G/[G,G],\qquad r=\dim T .
\]
A subgroup is dense in \(G\) if it projects densely to both \(S\)
and \(T\). Indeed its closure has Lie algebra projecting onto
\([\Lie G,\Lie G]\) in the decomposition into the semisimple part
and centre. Taking brackets shows that it contains the semisimple
part. Surjectivity to \(T\) gives the full Lie algebra.

\begin{proposition}\label{individual}
Fix a dense \(\rho:F_n\to G\) and \(1\le k\le n\), with \(k\ge2\)
if \(G\) is nonabelian. There is a rank-\(k\) free factor with dense image
in \(G\) if and only if some rank-\(k\) free factor has dense image
in \(T\). The two factors may differ.
\end{proposition}
\begin{proof}
Let \(t_1,\ldots,t_n\in T\) be the projected tuple in a chosen basis.
Write \(\Lambda=\operatorname{Hom}_{\rm cont}(T,\R/\Z)\).
Evaluation modulo torsion gives an injective rational linear map
\[
 e:\Lambda\otimes\mathbb Q\longrightarrow(\R/\mathbb Q)^n,\qquad
 e(\chi)_i=\chi(t_i)\pmod{\mathbb Q}.
\]
Indeed a nonzero integral character taking only torsion values on
the finitely many generators would have finite image on \(T\).
Conversely a proper closed subgroup of a torus is annihilated by a
nonzero character. Thus for any tuple the same evaluation map is
injective precisely when that tuple is dense.

Choose a finite-dimensional rational subspace \(B\subset\R/\mathbb Q\)
containing the coordinates of the image of \(e\). Let \(P\) be a
rational \(k\)-plane in \(\mathbb Q^n=F_n^{\rm ab}\otimes\mathbb Q\).
The torus test is injectivity of
\begin{equation}\label{torustest}
 \Lambda\otimes\mathbb Q\longrightarrow\operatorname{Hom}_{\mathbb Q}(P,B),
 \qquad \chi\longmapsto
        \left(v\longmapsto\sum_i v_i e(\chi)_i\right).
\end{equation}
When \(P\) is spanned by the abelianizations of a free basis of a
factor, this is exactly density of its torus projection. Every
rational \(k\)-plane arises in this way. Its intersection with
\(\Z^n\) is a direct summand, and integral basis changes lift to
Nielsen transformations.

The good planes form a Zariski open subset of the Grassmannian, by
minors in \eqref{torustest}. Suppose it is nonempty. We may choose
a preliminary free basis in which the first \(k\) entries generate
densely in \(S\), by the semisimple case. The good set of planes is
still nonempty in these coordinates. The case \(k=n\) is immediate.

Write \(g_j=\rho(x_j)\). Holding the last \(n-k\) basis members fixed,
make the changes
\[
          x_i\longmapsto x_i x_{k+1}^{a_{i,k+1}}\cdots x_n^{a_{in}},
                       \qquad 1\le i\le k .
\]
For each \(j>k\) infinitely many integers \(a\) have \(g_j^a\) in
any prescribed identity neighbourhood by compactness. Taking this
neighbourhood sufficiently small, independent choices of all these
exponents preserve dense generation in \(S\), by openness.
Their Cartesian product is Zariski dense in the affine space of
\(k\)-by-\((n-k)\) matrices. The resulting planes are the graphs
of these matrices, so are Zariski dense in the Grassmannian.
Choose exponents meeting the good open set. The resulting free factor
is dense in both projections, as required.
\end{proof}

\paragraph{Proof of Theorem~\ref{redundancy}.}
Starting with the full \(r\)-dimensional character space, select
coordinates of \(e\) one at a time, each strictly reducing the
common kernel until it is zero. Injectivity ensures this is possible.
At most \(r\) coordinates suffice. Enlarge the resulting coordinate
plane to the rank in the statement and apply
Proposition~\ref{individual}.

To see sharpness, one generator cannot be dense in a nonabelian
compact group. For the torus obstruction put \(s=\min\{n,r\}>0\)
and identify \(T=(\R/\Z)^r\). Prescribe the first \(s\) torus
coordinates of the \(i\)-th generator to be
\[
           \alpha e_i\quad (1\le i\le s),\qquad
           0\quad(i>s),
\]
where now \(e_i\) are standard coordinate vectors and \(\alpha\)
is irrational. If \(r>s\), fill the extra coordinates of the first
generator by numbers rationally independent together with \(1,\alpha\),
using zeros elsewhere. The resulting tuple generates densely in \(T\)
by the character test. But any fewer than \(s\) words have first
\(s\) coordinates given by \(\alpha\) times integer vectors admitting
a common nonzero integral annihilator. They cannot generate densely.

Prescribe also a dense tuple in \(S\) and lift the two prescriptions
simultaneously to \(G\), using the surjection \(G\to S\times T\)
(which is onto by its differential and connectedness). The lift is
dense and has the required obstruction. This proves sharpness and,
for \(n\ge3\), gives the stated criterion \(r<n\) for redundancy of
every dense tuple. The trivial group satisfies the criterion directly.
\hfill\(\square\)

\paragraph{Primitive elements and Zelmanov's conjecture.}
We return to the question raised in the introduction. The following
consequence of Theorem~\ref{main} applies even when the closure of
the image is disconnected. For a more general discussion of cosets
with constant characteristic polynomial see \cite{AG}.

\begin{corollary}[Zelmanov's conjecture for unitary representations]\label{primitive}
Let \(n\ge3\) and \(\rho:F_n\to\U(d)\). If the images of the primitive
elements have only finitely many characteristic polynomials, then
\(\rho(F_n)\) is virtually abelian.
In particular this holds if every primitive element has finite-order
image. In that case the complex Zariski closure of the image cannot
be a connected nonabelian simple group.
\end{corollary}

\begin{proof}
Put \(K=\overline{\rho(F_n)}\) and \(g=\rho(x_1)\) for a basis element
\(x_1\). Projecting the orbit closure in Theorem~\ref{main} onto the
first coordinate shows that the closure of the primitive images
contains \(gK^\circ\). By continuity and connectedness the
characteristic polynomial is constant on this coset.

Suppose \(S=[K^\circ,K^\circ]\) is nontrivial. Fix a maximal torus
\(T\) of \(S\) and an open Weyl chamber in \(\Lie T\). Conjugation by
\(g\) preserves \(S\). Since \(S\) acts transitively on such pairs,
we can choose \(s\in S\) so that \(sg\) preserves both \(T\) and the
chamber. Its action on \(\Lie T\) has finite order, since it permutes
the roots and these span the dual. Averaging a vector in the chamber
over this action gives a fixed vector \(X\) still in the chamber,
hence nonzero. The commuting unitary matrices \(sg\) and
\(\exp(tX)\) are simultaneously diagonalizable. At least one eigenvalue
of \(sg\exp(tX)\) varies with \(t\), contradicting constancy on
\(gK^\circ\). Thus \(K^\circ\) is abelian and has finite index in \(K\).

Finally, Selberg's lemma gives a common bound on the orders of torsion
elements in \(\rho(F_n)\), hence only finitely many characteristic
polynomials under the torsion hypothesis. The identity component of
the complex Zariski closure of a virtually abelian group is abelian.
\end{proof}

For connected \(K\) the argument is particularly short. The primitive
images are dense in \(K\), so their having bounded exponent would
force \(K\) to be trivial. Thus every dense representation into a
nontrivial compact connected Lie group maps some primitive element
to an element of infinite order.

\paragraph{Simultaneous approximation.}
For finitely
many dense representations into the same compact connected adjoint
simple group, pairwise inequivalent under continuous automorphisms of
the target, a single change of basis can simultaneously approximate arbitrary
prescribed target tuples in all representations. To see this, their joint image is dense by induction.
A closed subdirect subgroup obtained by adjoining one further simple
factor is either the product or the graph of a surjection from the
preceding product. Such a surjection factors through one coordinate
and is an automorphism there. Now apply Theorem~\ref{main} to the product.

\end{document}